\documentclass[11pt]{article}
\usepackage{amsmath,amssymb,amsthm,booktabs}
\usepackage[margin=1in]{geometry}
\usepackage{mathdraw}
\usepackage[hidelinks]{hyperref}

\newtheorem{theorem}{Theorem}[section]
\newtheorem{lemma}[theorem]{Lemma}
\newtheorem{proposition}[theorem]{Proposition}
\theoremstyle{definition}
\newtheorem{definition}[theorem]{Definition}
\newtheorem{example}[theorem]{Example}

\title{Dynamic Seidel Switching}
\author{Severino V. Gervacio,\quad John Daniel S. Detablan\\
Department of Mathematics and Statistics, College of Science\\
De La Salle University, 0922 Manila, Philippines
}

\date{}

\begin{document}
\maketitle

\begin{abstract}
We introduce dynamic Seidel switching. A rule assigns a subset of
vertices to each graph in a way that is preserved by isomorphisms.
At each step we apply Seidel switching, reversing adjacency between
the selected vertices and their complement, and then use the same
rule to select vertices in the resulting graph. We study the rules
\(T_{r,m}\) that select vertices whose degrees are congruent to \(r\)
modulo \(m\).

The single rule \(T_{2,4}\) gives unbounded periods on paths. For each
\(t\ge1\), the path \(P_{8t+2}\) is periodic from the start, and its
labeled period and its period up to isomorphism are equal and at
least \(4t+1\). Reflection reduces the iteration to an affine map
on \(\mathbb F_2^{4t}\). If \(f_t(X)\) is the characteristic
polynomial of its linear part, the exact period is the least
\(p>0\) for which \((X+1)f_t(X)\mid X^p-1\) over \(\mathbb F_2\).
We also prove that the transient lengths on labels and up to
isomorphism agree for any relabeling-equivariant graph operator
on a finite fixed vertex set. We determine the orbits of wheels
and complete tripartite graphs under every modular rule and
those of fans under the residue-zero rules. Every cycle graph
is fixed under every modular rule.
\end{abstract}


\section{Introduction}

Seidel switching arose in the study of equiangular lines and
two-graphs \cite{VanLintSeidel,Seidel}. Given a graph \(G\) and a
subset \(S\) of its vertices, the switch \(G^S\) changes each edge
between \(S\) and its complement to a nonedge and each nonedge
between them to an edge. Adjacencies within either set are preserved.

We introduce \emph{dynamic Seidel switching} by choosing the set
at each step from the graph obtained at the preceding step. Let
\(\gamma\) be a rule that assigns a vertex set \(\gamma(H)\) to
each graph \(H\). Starting at \(G_0=G\), we form
\[
G_{i+1}=G_i^{\gamma(G_i)}\qquad (i\ge0).
\]
The same rule is used at every step, and the selected vertices
may change as the graph changes. We require that an isomorphism
from \(H\) to \(H'\) carry \(\gamma(H)\) to \(\gamma(H')\).
Then the iteration also defines an orbit on isomorphism classes.
We presented examples of this iteration at ALGECOM \cite{GD}.

The vertex set is fixed, so an iterate must eventually recur.
The number of steps before the orbit enters its repeating part is
the \emph{transient length}, and the length of that repeating part
is the \emph{period}. Both quantities can be measured on the given
vertex set or up to isomorphism. For example, if the rule selects an
identity Seidel switch, the isomorphism class is fixed
\cite{Identity}. Earlier work on degree conditions for Seidel
switching has asked whether a switching class contains a graph with
prescribed degrees, such as a regular representative
\cite{Parameterized}. Here the degrees in the current graph
determine the next switch and hence the entire orbit.

For \(m\ge2\) and \(0\le r<m\), the modular rule \(T_{r,m}\)
switches at the vertices whose current degrees are congruent to
\(r\) modulo \(m\). For example, under \(T_{2,4}\) the first switch
of the path \(1,2,3,4,5\) selects \(\{2,3,4\}\).
The degrees after this switch, in vertex order, are \(2,2,4,2,2\).
The next switch therefore selects \(\{1,2,4,5\}\).

Our main result is that the single rule \(T_{2,4}\) gives
arbitrarily long periods on paths. For every \(t\ge1\), the path
\(P_{8t+2}\) returns to its initial state and has period at least
\(4t+1\) (Theorem~\ref{thm:paths}). Its exact period is the least
positive \(p\) such that
\[
 (X+1)f_t(X)\mid X^p-1\quad\text{in } \mathbb F_2[X],
\]
where \(f_t\) is the characteristic polynomial of the linear part
of the affine update in \eqref{eq:path}
(Proposition~\ref{prop:exactpath}).

Reflection has two roles in the proof. It pairs the vertices of
the original path, leaving \(4t\) independent membership bits once
the two endpoints are excluded. It also fixes every iterate. We show
that any isomorphism between two switches of a path of order at least
nine acts as an automorphism of the original path. Its only possibilities
are the identity and reflection, so an isomorphism between iterates
forces equality on the given vertex set. The polynomial criterion
therefore computes both periods.

We also determine the transient lengths and periods of wheels
and complete tripartite graphs under every modular rule, and of
fans for \(r=0\). For the transients, we prove more generally
that the time of entry into the eventual cycle is the same on
the given vertex set and up to isomorphism.

All graphs considered here are finite and simple and have at least
one vertex. We denote the degree of a vertex \(v\) in \(G\) by
\(d_G(v)\). The path and cycle of order \(k\) are denoted by \(P_k\)
and \(C_k\), respectively. We write \(F_k=K_1\vee P_k\) and
\(W_{k+1}=K_1\vee C_k\), where \(\vee\) denotes the join. Thus the
subscript in \(F_k\) counts the path vertices and \(W_{k+1}\) has
\(k+1\) vertices. We use \(\sqcup\) for disjoint union.

\section{Dynamic Seidel switch functions}

Let \(V\) be a fixed vertex set. The \emph{cut} determined by
\(S\subseteq V\) is the set
\[
 C(S)=\{uv:u\in S,\ v\in V\setminus S\}.
\]
It includes all unordered pairs across the two sets, including pairs
that are nonedges of \(G\). If \(G^S\) denotes the graph obtained by
switching \(G\) with respect to \(S\), then
\[
 E(G^S)=E(G)\triangle C(S),
\]
where \(\triangle\) denotes symmetric difference. Since the cuts of
complementary sets are equal, \(G^S=G^{V\setminus S}\). Also,
\begin{equation}\label{eq:composition}
 (G^S)^R=G^{S\triangle R}.
\end{equation}
Indeed, a pair belongs to \(C(S)\) precisely when the sum of the
membership indicators of its two vertices in \(S\) is odd. Hence
\(C(S)\triangle C(R)=C(S\triangle R)\).

\begin{definition}
A \emph{dynamic Seidel switch function} assigns to each graph \(G\)
a subset \(\gamma(G)\) of its vertex set such that
\[
 \varphi(\gamma(G))=\gamma(H)
\]
for every isomorphism \(\varphi:G\to H\). The associated graph operator
is defined by \(T_\gamma(G)=G^{\gamma(G)}\).
\end{definition}

Let \(G_0=G\) and \(G_{i+1}=T_\gamma(G_i)\) for \(i\ge0\). The
\emph{transient length} is the least index \(i\ge0\) for which
\(G_{i+p}=G_i\) for some \(p>0\). The \emph{period} is the least
such \(p\) at that index. We call \(G\) \emph{periodic} if its
transient length is zero. We also use these terms up to isomorphism,
with \(G_{i+p}\simeq G_i\) in place of equality. The same isomorphism
that takes \(G\) to \(H\) takes \(T_\gamma(G)\) to \(T_\gamma(H)\),
so the operator on isomorphism classes is well defined.

In \cite{Fundamental}, the transient length up to isomorphism is
called the \emph{tail length}, and a graph with nonempty iterates
is called periodic if its orbit is eventually periodic up to
isomorphism, even when the tail length is positive.
By the fundamental theorem on graph operators,
an orbit either reaches the graph with no vertices, has orders
tending to infinity, or is eventually periodic up to isomorphism.
Since every Seidel switch preserves the nonempty vertex set, only
the third case occurs for \(T_\gamma\). The next proposition gives
eventual periodicity on the given vertex set and bounds the number
of distinct labeled iterates.

\begin{proposition}\label{prop:orbit}
Every orbit is eventually periodic. If \(G\) has order \(n\), its
orbit contains at most \(2^{n-1}\) distinct labeled graphs.
\end{proposition}
\begin{proof}
By \eqref{eq:composition},
\[
 G_j=G^{S_j},\qquad S_0=\varnothing,\qquad
 S_{j+1}=S_j\triangle\gamma(G_j).
\]
We call \(S_j\) the cumulative switching set at step \(j\).
Complementary sets give the same graph, so at most \(2^{n-1}\)
graphs can occur. Once a graph recurs, the following iterates repeat.
\end{proof}

\begin{proposition}\label{prop:transient}
Let \(V\) be finite and let \(T\) be an operator on graphs on \(V\)
that commutes with every permutation of \(V\). For every starting
graph, the labeled transient length and the transient length up to
isomorphism are equal. The period up to isomorphism divides the
labeled period.
\end{proposition}
\begin{proof}
Write \(G_j=T^j(G)\). If \(G_{j+q}=\pi(G_j)\) for a permutation
\(\pi\) and some \(q>0\), equivariance gives
\[
 G_{j+aq}=\pi^a(G_j)\qquad(a\ge1)
\]
by induction on \(a\). Taking \(a\) to be the order of \(\pi\) gives
a labeled return to \(G_j\). Conversely a labeled return is an
isomorphism return. The eligible indices \(j\) thus have the same
minimum. The labeled cycle projects to the cycle of isomorphism
classes, so its length is a multiple of the period of that cycle.
\end{proof}

On a fixed labeled switching class all its graphs are periodic if and
only if \(T_\gamma\) restricts to a bijection. This follows since
every permutation of a finite set is a union of cycles, and a map
whose points all lie on cycles is a permutation.

For integers \(m\ge2\) and \(0\le r<m\), let
\[
 \gamma_{r,m}(G)=\{v:d_G(v)\equiv r\pmod m\}.
\]
We denote the associated operator by \(T_{r,m}\). In particular, an
isolated vertex is selected by the rule with \(r=0\).

\begin{lemma}\label{lem:degree}
Let \(S\subseteq V(G)\), and let \(b_S(v)\) be the size of the side of
the cut opposite \(v\). If \(c_S(v)\) is the number of neighbors of
\(v\) in \(G\) across the cut, then
\[
 d_{G^S}(v)=d_G(v)+b_S(v)-2c_S(v),\qquad
 |E(G^S)|=|E(G)|+|S|\,|V(G)\setminus S|-2|E(G)\cap C(S)|.
\]
\end{lemma}
\begin{proof}
The switch deletes the existing edges across the cut and adds all
the missing edges across it. Counting at \(v\) gives the first
identity. Counting over all pairs across the cut gives the second.
\end{proof}

\section{Two rules with short orbits}

\begin{proposition}\label{prop:parity}
The rules with residues \(0\) and \(1\) modulo \(2\) define the same
operator, denoted here by \(T\). On even-order graphs \(T^2(G)=G\).
On odd-order graphs all vertices of \(T(G)\) have even degree, and
\(T^2(G)=T(G)\).
\end{proposition}
\begin{proof}
The two parity classes are complementary. Use the set \(S\) of
odd-degree vertices as the switching set. By the handshaking lemma
\(|S|\) is even. If the order of \(G\) is even, both sides of the cut
have even size. Lemma~\ref{lem:degree} shows that all degree parities
are preserved, and a second switch with respect to \(S\) restores
\(G\). If the order is odd, the parity changes on \(S\) and is
preserved outside \(S\). Thus the next switching set of odd-degree
vertices is empty.
\end{proof}

For odd order, the all-even graph reached by this rule is the
unique graph with all degrees even in its labeled switching class.
Indeed, a nonempty proper cut has one side of odd size, so switching
changes the parities on the opposite side. For the relation between
switching classes and even graphs, see \cite{MallowsSloane}.

\begin{figure}[htbp]
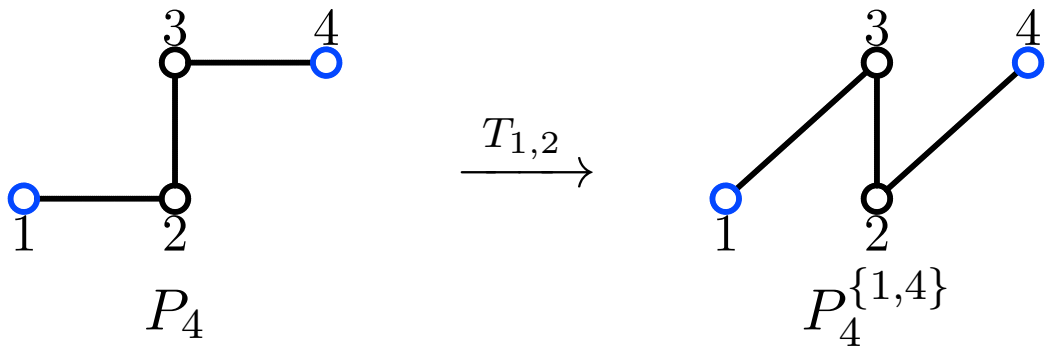

\centering
\SetUnits[cm] (1,1,1)
\PlotSize 5
\begin{tabular}{@{}c@{\qquad}c@{\qquad}c@{}}
\pic
  \Edge (0,0) (1,0) (1,0) (1,0.9) (1,0.9) (2,0.9)
  \SimpleVertex{black}
  \Vertex (1,0) (1,0.9)
  \SimpleVertex{blue}
  \Vertex (0,0) (2,0.9)
  \Align[c] (\small\(1\)) (0,-0.23)
  \Align[c] (\small\(2\)) (1,-0.23)
  \Align[c] (\small\(3\)) (1,1.13)
  \Align[c] (\small\(4\)) (2,1.13)
\cip
&
\raisebox{12pt}{\(\xrightarrow{\;T_{1,2}\;}\)}
&
\pic
  \Edge (0,0) (1,0.9) (1,0) (1,0.9) (1,0) (2,0.9)
  \SimpleVertex{black}
  \Vertex (1,0) (1,0.9)
  \SimpleVertex{blue}
  \Vertex (0,0) (2,0.9)
  \Align[c] (\small\(1\)) (0,-0.23)
  \Align[c] (\small\(2\)) (1,-0.23)
  \Align[c] (\small\(3\)) (1,1.13)
  \Align[c] (\small\(4\)) (2,1.13)
\cip
\\[-1pt]
\(P_4\) & & \(P_4^{\{1,4\}}\)
\end{tabular}
\caption{The switch on \(P_4\) at the two odd-degree vertices
\(1\) and \(4\), shown in blue. The switched graph is the path
\(1,3,2,4\).}
\label{fig:parity-path}
\end{figure}

For example, if \(P_4\) has edges \(12,23,34\), its switch with
respect to \(\{1,4\}\) has edges \(13,23,24\)
(Figure~\ref{fig:parity-path}). Thus the labeled period is two and
the period up to isomorphism is one. On \(P_3\) the switch at the
two leaves gives the edgeless graph, which is fixed.

A switching set may also be defined by membership in a subgraph.
Let \(B(G)\) be the set of vertices that belong to a triangle, and
let \(T_B(G)=G^{B(G)}\).

\begin{proposition}\label{prop:triangle}
The operator \(T_B\) is idempotent. Its fixed graphs are precisely
the triangle-free graphs and the graphs in which every vertex
belongs to a triangle.
\end{proposition}
\begin{proof}
Put \(S=B(G)\). Each triangle of \(G\) is contained in \(S\) and
persists after switching. Suppose that \(G\) has a triangle with
vertices \(a,b,c\). A vertex \(v\) outside \(S\) has at most one
neighbor among \(a,b,c\), since two such neighbors would put \(v\)
in a triangle. After switching, \(v\) is adjacent to at least two
vertices of this triangle, and hence belongs to a triangle in
\(G^S\). Thus the next switching set is the entire vertex set.
If \(G\) is triangle-free, the switching set is empty. Finally,
a nonempty proper switching set changes the edge set, since its
cut is nonempty.
\end{proof}

\section{Wheels and complete multipartite graphs}

\subsection{Wheels}

Let \(H_k=C_k\sqcup K_1\), where the isolated vertex has the label of
the hub of \(W_{k+1}\). The degrees on the hub and rim are \(k,3\) in
\(W_{k+1}\) and \(0,2\) in \(H_k\).

\begin{theorem}\label{thm:wheel}
The orbit starting at \(W_{k+1}\) has the behavior given below.
If the condition in the middle column fails, the wheel is fixed.
\begin{center}
\small
\begin{tabular}{@{}lll@{}}
\toprule
Rule & Condition for a change & Behavior after a change\\
\midrule
\(m=2\) & \(k\) even & fixed at \(H_k\)\\
\(m=3,\ r=0\) & \(k\not\equiv0\pmod3\) & period two\\
\(m=3,\ r=1\) & \(k\equiv1\pmod3\) & fixed at \(H_k\)\\
\(m=3,\ r=2\) & \(k\equiv2\pmod3\) & period two\\
\(m\ge4,\ r=0,2\) & \(k\equiv r\pmod m\) & period two\\
\(m\ge4,\ r=3\) & \(k\not\equiv3\pmod m\) & fixed at \(H_k\)\\
\(m\ge4,\ r=1\) or \(4\le r<m\) & \(k\equiv r\pmod m\) & fixed at \(H_k\)\\
\bottomrule
\end{tabular}
\end{center}
\end{theorem}
\begin{proof}
All rim vertices have the same degree. The wheel changes precisely
when the hub is selected and the rim is unselected, or conversely.
In either case the switch deletes exactly the spokes. Thus the
wheel goes to \(H_k\) if and only if exactly one of \(k,3\) is
congruent to \(r\) modulo \(m\). Similarly, \(H_k\) returns to the
wheel if and only if exactly one of \(0,2\) is congruent to \(r\).
This gives the table. The two graphs have different numbers of
edges, so the transient lengths and periods are the same up to
isomorphism.
\end{proof}

\subsection{Complete multipartite graphs}\label{sec:multipartite}

Let the parts of a complete multipartite graph have sizes
\(n_1,\ldots,n_\ell\). Each part is either entirely selected or
entirely unselected at every step, since its vertices have the same
degree. A cumulative switching set therefore divides the parts
into two groups. Parts in different groups have no edges between
them. Each group induces the complete multipartite graph on its
own parts. A vertex in a part of size \(n_i\) in a group of total
size \(N\) has degree \(N-n_i\). This determines the next switch
from the part sizes.

\begin{theorem}\label{thm:tripartite}
Let \(G=K_{a,b,c}\), where \(a,b,c>0\), and let \(h\) count the part
sizes congruent to \(r\pmod m\). Test \(b+c,a+c,a+b\) for membership
in the residue class. If all or none pass the test, \(G\) is fixed.
Otherwise the first switch isolates one part and the orbit is
determined by the following table.
\begin{center}
\small
\begin{tabular}{@{}lll@{}}
\toprule
Residue & Number of matching sizes & Behavior from \(G\)\\
\midrule
\(r=0\) & \(h=0,1\) & period two\\
\(r=0\) & \(h=2\) & fixed after one switch\\
\(r\ne0\) & \(h=0\) & fixed after one switch\\
\(r\ne0\) & \(h=1\) & fixed after one switch if the matching part is isolated,\\
 & & and after two switches otherwise\\
\(r\ne0\) & \(h=2\) & period two\\
\bottomrule
\end{tabular}
\end{center}
When \(h=3\), the initial graph is fixed.
\end{theorem}
\begin{proof}
Denote by \(H_A\) the graph with part \(A\) isolated and the other
two parts joined. Define \(H_B,H_C\) similarly. These and \(G\)
are the four possible labeled states. If \(H_A\) is the current
state, the degrees on \(A,B,C\) are \(0,c,b\), respectively.

Suppose first that \(r=0\). If \(h=0\), the isolated part is the
only part selected in any \(H_A,H_B,H_C\), and the next switch
returns to \(G\). If \(h=1\), the only part that can be selected
in \(G\) is the unique part of size \(0\bmod m\). If this part
is selected, it is isolated after the first switch and is selected
again, giving a return. If \(h=2\), the two matching parts have
nonzero degree modulo \(m\) in \(G\), and the third part has
degree \(0\bmod m\). The first switch isolates the third part.
All degrees in that state are \(0\bmod m\), so it is fixed.

Now suppose that \(r\ne0\). The isolated part of any \(H_A,H_B,H_C\)
is unselected. If neither of the two other sizes matches \(r\),
the state is fixed. If both match, both joined parts are selected
and the next switch returns to \(G\). If exactly one matches, the
joined part of the other size is selected, and switching isolates
the matching part. This proves the cases \(h=0,1\).
If \(h=2\), the two matching parts have congruent degrees in \(G\)
and must agree in their selection status. A change from \(G\)
therefore isolates the third part, after which both joined parts
are selected and \(G\) is restored. If \(h=3\), all three degrees
are congruent in \(G\), for either value of \(r\).

The graph \(G\) is connected and each of the other states has
isolated vertices. In the two-step case the first isolated part and
the matching part have different sizes, so the two states have
different numbers of isolated vertices. This proves exactness
also up to isomorphism.
\end{proof}

For instance, under \(T_{1,3}\) the graph \(K_{3,1,2}\) goes to
\(K_{3,1}\sqcup 2K_1\) and then to \(K_{3,2}\sqcup K_1\), which is fixed.

\section{Fans}

\subsection{The rules with residue zero}

In this section \((\mu,p)\) denotes the transient length and the
eventual period, respectively. Unless stated otherwise the pair
is the same for labeled graphs and up to isomorphism.

\begin{theorem}\label{thm:fans}
For \(F_k=K_1\vee P_k\), \(k\ge1\), the orbit under \(T_{0,m}\)
is given in the following table. The labeled and isomorphism
periods agree except for \(F_5\) under \(T_{0,2}\), whose period
up to isomorphism is one.
\begin{center}
\small
\begin{tabular}{@{}lll@{}}
\toprule
Modulus & Condition & \((\mu,p)\)\\
\midrule
\(m=2\) & \(k=1,2\) & \((0,1)\)\\
 & even \(k\ge4\) & \((1,1)\)\\
 & odd \(k\ge3\) & \((0,2)\)\\
\addlinespace
\(m=3\) & \(k=1,2\) & \((0,1)\)\\
 & \(k=3\) & \((0,2)\)\\
 & \(k\ge4,\ k\equiv1\pmod3\) & \((1,1)\)\\
 & \(k\ge5,\ k\equiv2\pmod3\) & \((0,3)\)\\
 & \(k\ge6,\ k\equiv0\pmod3\) & \((3,1)\)\\
\addlinespace
\(m\ge4\) & \(m\mid k\) & \((0,2)\)\\
 & \(m\nmid k\) & \((0,1)\)\\
\bottomrule
\end{tabular}
\end{center}
\end{theorem}

\begin{proof}
The fans \(F_1,F_2\) are complete and are fixed by every modular
rule. For \(k\ge3\), the path endpoints have degree two, the
interior path vertices have degree three, and the hub has degree
\(k\).

For \(m=2\) use the odd-degree set as in
Proposition~\ref{prop:parity}. If \(k\) is odd, the odd-degree
vertices are the hub and the interior path vertices. We may
thus switch with respect to the two endpoints. The change in the
number of edges is \(2(k-1)-8=2k-10\), since four original edges
cross this cut. For odd \(k\ne5\), the edge counts differ.
For \(k=5\), label the original hub \(0\) and the path vertices
\(1,\ldots,5\). After switching, vertex \(3\) is the hub and
the other vertices induce the path \(1,4,0,2,5\).
Thus the labeled period is two and the period up to isomorphism
is one.
For even \(k\ge4\), the fan has odd order and the interior vertices
have odd degree, so the first switch gives an all-even graph
distinct up to isomorphism from the fan.

For \(m\ge4\), only the hub can be selected in \(F_k\). If it is
selected, the switch gives \(P_k\sqcup K_1\). Only its isolated hub
has degree divisible by \(m\), so the next switch restores \(F_k\).
The two edge counts differ.

It remains to consider \(m=3\). Denote the path vertices by
\(1,\ldots,k\), and always choose the representative of the
cumulative set that excludes the hub. If the cumulative set has
\(w\) vertices, put \(s_i=1\) for its members and \(s_i=0\)
otherwise. Let \(p_i=d_{P_k}(i)\) and let \(c_i\) count the path
neighbors with bit different from \(s_i\). By
Lemma~\ref{lem:degree}, the current degrees are
\begin{equation}\label{eq:fan}
 d_0=k-w,\qquad
 d_i=p_i-2c_i+
 \begin{cases}
  1+w,&s_i=0,\\
  k-w,&s_i=1.
 \end{cases}
\end{equation}
Here \(d_0\) is the degree of the hub.

If \(k\equiv1,2\pmod3\) and \(k\ge4\), the first cumulative set
is \(I=\{2,\ldots,k-1\}\). At this state the hub has degree two,
the endpoints have degree \(k-2\), the vertices next to the
endpoints have degree two, and all other path vertices have
degree four. If \(k\equiv1\), the switching set is empty. If
\(k\equiv2\), the endpoints are selected, so the next cumulative
set is the entire path. This state is \(P_k\sqcup K_1\), and the
isolated hub is selected at the next step to restore \(F_k\).
The edge counts at the initial state, at \(I\), and at the entire
path are \(2k-1,3k-7,k-1\), respectively. The first two counts
differ for \(k\equiv1,2\); all three are distinct for \(k\equiv2\).

Suppose \(k\equiv0\pmod3\) and \(k\ge9\). The first cumulative set
is \(\{1,k\}\). At this state the selected path vertices are
\(1,2,k-1,k\), and the hub is unselected. Hence the next
cumulative set is \(\{2,k-1\}\). The selected vertices in this
state are \(3,k-2\), so the third cumulative set is
\(\{2,3,k-2,k-1\}\). These selections follow from \eqref{eq:fan}.
At the third state, the hub and the four vertices in the
cumulative set have degree \(k-4\). The endpoints have degree
four, the vertices \(4,k-3\) have degree five, and all remaining
vertices have degree seven. Thus the third state is fixed.
Each earlier state has vertices of degree divisible by three,
so none is isomorphic to the fixed graph.

For \(k=6\), the successive cumulative sets are
\(\varnothing,\{1,6\},\{2,5\},\{2,3,4,5\}\). The last degree
vector in the order \(0,1,\ldots,6\) is \((2,4,2,4,4,2,4)\),
and each preceding state has a vertex of degree divisible by
three. For \(k=3\), the selected vertices are initially the hub
and the middle path vertex, and after switching they are the
two isolated endpoints. The two switching sets are complementary.
The two graphs have five and one edges, respectively.
\end{proof}

\begin{figure}[htbp]
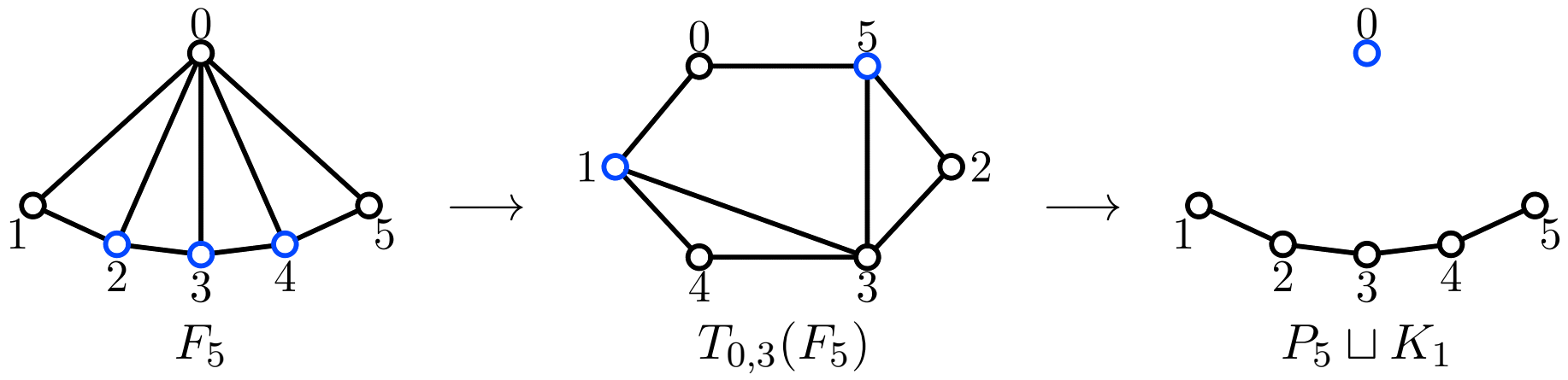

\centering
\SetUnits[cm] (1,1,1)
\PlotSize 5
\begin{tabular}{@{}c@{\quad}c@{\quad}c@{\quad}c@{\quad}c@{}}
\pic
  \Edge (0,0.3) (0.65,0) (0.65,0) (1.3,-0.08)
        (1.3,-0.08) (1.95,0) (1.95,0) (2.6,0.3)
  \Edge (1.3,1.48) (0,0.3) (1.3,1.48) (0.65,0)
        (1.3,1.48) (1.3,-0.08) (1.3,1.48) (1.95,0)
        (1.3,1.48) (2.6,0.3)
  \SimpleVertex{black}
  \Vertex (1.3,1.48) (0,0.3) (2.6,0.3)
  \SimpleVertex{blue}
  \Vertex (0.65,0) (1.3,-0.08) (1.95,0)
  \Align[c] (\small\(0\)) (1.3,1.71)
  \Align[c] (\small\(1\)) (-0.12,0.08)
  \Align[c] (\small\(2\)) (0.65,-0.25)
  \Align[c] (\small\(3\)) (1.3,-0.33)
  \Align[c] (\small\(4\)) (1.95,-0.25)
  \Align[c] (\small\(5\)) (2.72,0.08)
\cip
&
\raisebox{18pt}{\(\longrightarrow\)}
&
\pic
  \Edge (0.65,1.48) (0,0.7) (0.65,1.48) (1.95,1.48)
        (1.95,1.48) (2.6,0.7) (2.6,0.7) (1.95,0)
        (1.95,0) (0.65,0) (0.65,0) (0,0.7)
  \Edge (0,0.7) (1.95,0) (1.95,1.48) (1.95,0)
  \SimpleVertex{black}
  \Vertex (0.65,1.48) (2.6,0.7) (1.95,0) (0.65,0)
  \SimpleVertex{blue}
  \Vertex (0,0.7) (1.95,1.48)
  \Align[c] (\small\(0\)) (0.65,1.71)
  \Align[c] (\small\(1\)) (-0.22,0.7)
  \Align[c] (\small\(2\)) (2.83,0.7)
  \Align[c] (\small\(3\)) (1.95,-0.23)
  \Align[c] (\small\(4\)) (0.65,-0.23)
  \Align[c] (\small\(5\)) (1.95,1.71)
\cip
&
\raisebox{18pt}{\(\longrightarrow\)}
&
\pic
  \Edge (0,0.3) (0.65,0) (0.65,0) (1.3,-0.08)
        (1.3,-0.08) (1.95,0) (1.95,0) (2.6,0.3)
  \SimpleVertex{black}
  \Vertex (0,0.3) (0.65,0) (1.3,-0.08) (1.95,0) (2.6,0.3)
  \SimpleVertex{blue}
  \Vertex (1.3,1.48)
  \Align[c] (\small\(0\)) (1.3,1.71)
  \Align[c] (\small\(1\)) (-0.12,0.08)
  \Align[c] (\small\(2\)) (0.65,-0.25)
  \Align[c] (\small\(3\)) (1.3,-0.33)
  \Align[c] (\small\(4\)) (1.95,-0.25)
  \Align[c] (\small\(5\)) (2.72,0.08)
\cip
\\[-1pt]
\(F_5\) & & \(T_{0,3}(F_5)\) & & \(P_5\sqcup K_1\)
\end{tabular}
\caption{The three states of the orbit of \(F_5\) under \(T_{0,3}\).
Blue vertices form the switching set in each state. Switching at
the isolated vertex \(0\) in the third state restores \(F_5\).}
\label{fig:fan-orbit}
\end{figure}

\begin{example}
The fan \(F_5\) has period three under \(T_{0,3}\). The switching
sets are the three interior path vertices, the two endpoints,
and the isolated hub, in that order. The graphs have \(9,8,4\)
edges, respectively, as shown in Figure~\ref{fig:fan-orbit}.
\end{example}

\subsection{Two examples with nonzero residue}

The same recurrence can be used for \(r\ne0\). In
\eqref{eq:fan} the bit at \(i\) is updated by adding,
modulo two, the indicators for selecting \(i\) and the hub.
The second indicator keeps the representative free of the hub.

For \(F_{11}\) under \(T_{2,3}\), the transient length is one
and the period is ten. For \(F_{15}\) under \(T_{3,4}\), the fan
itself has period \(35\). In the latter orbit, only the iterate
at step \(31\), counted from step zero, has \(25\) edges.
A smaller period up to isomorphism would repeat that edge count
within the labeled cycle. Details for reproducing these examples
are given in Section~\ref{sec:computation}.

\section{Cycles and paths}

\subsection{Cycles}

Let \(n\ge3\). Since each vertex of \(C_n\) has degree two, the
switching set \(\gamma_{r,m}(C_n)\) is the full vertex set if
\(2\equiv r\pmod m\) and is empty otherwise. In either case the
cut is empty. Thus \(T_{r,m}(C_n)=C_n\) for every \(m\ge2\) and
every residue \(r\). The transient length is zero and the period
is one, both on the given vertex set and up to isomorphism.

The same argument applies to every regular graph under a modular
rule. More generally, let \(G\) be vertex-transitive and let
\(\gamma\) be any dynamic Seidel switch function. If one vertex is
in \(\gamma(G)\), then every vertex belongs to \(\gamma(G)\), since
an automorphism can take the first vertex to any other vertex.
Thus \(\gamma(G)\) is empty or full, and \(G\) is fixed. In
particular, this holds for every cycle under all the rules
considered here.

\subsection{Unbounded periods of paths}

We now consider the operator \(T_{2,4}\) on paths. The rule is
fixed throughout this subsection.

\begin{lemma}\label{lem:pathiso}
If \(n\ge9\), every nonempty proper Seidel switch on \(P_n\)
strictly increases its number of edges. If two switched copies
of \(P_n\) are isomorphic, any isomorphism between them is an
automorphism of the original \(P_n\) on the given vertex set.
\end{lemma}
\begin{proof}
Let \(a\) be the size of the smaller side of the cut. At most
\(2a\) edges of \(P_n\) cross the cut, since the maximum degree
is two. There are \(a(n-a)\) pairs across the cut and
\(n-a\ge5\). By Lemma~\ref{lem:degree}, the change in edge count
is at least \(a(n-a)-4a>0\).

Let \(\varphi:P_n^S\to P_n^R\) be an isomorphism. Relabeling the
original path by \(\varphi\) gives
\[
 \varphi(P_n)=P_n^{R\triangle\varphi(S)}.
\]
The graph on the left has \(n-1\) edges. The first assertion
shows that the cumulative switch on the right is empty or full.
Thus \(\varphi(P_n)=P_n\).
\end{proof}

\begin{theorem}\label{thm:paths}
For every integer \(t\ge1\), the path \(P_{8t+2}\) is periodic
under \(T_{2,4}\). Its period is at least \(4t+1\), both on the
given vertex set and up to isomorphism. In particular, the
periods of paths under \(T_{2,4}\) are unbounded.
\end{theorem}

\begin{figure}[htbp]
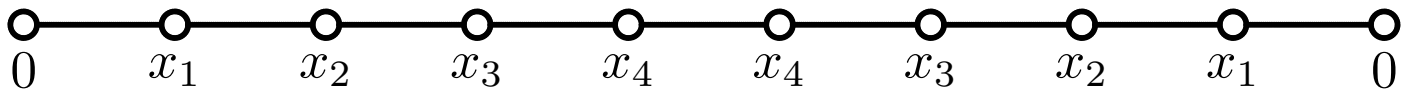

\centering
\SetUnits[cm] (1,1,1)
\PlotSize 5
\leavevmode
\pic
  \Edge (0,0) (1,0) (1,0) (2,0) (2,0) (3,0)
        (3,0) (4,0) (4,0) (5,0) (5,0) (6,0)
        (6,0) (7,0) (7,0) (8,0) (8,0) (9,0)
  \SimpleVertex{black}
  \Vertex (0,0) (1,0) (2,0) (3,0) (4,0)
          (5,0) (6,0) (7,0) (8,0) (9,0)
  \Align[c] (\small\(0\)) (0,-0.3) (9,-0.3)
  \Align[c] (\small\(x_1\)) (1,-0.3) (8,-0.3)
  \Align[c] (\small\(x_2\)) (2,-0.3) (7,-0.3)
  \Align[c] (\small\(x_3\)) (3,-0.3) (6,-0.3)
  \Align[c] (\small\(x_4\)) (4,-0.3) (5,-0.3)
\cip\par
\caption{Membership bits for a cumulative switching set on
\(P_{10}\), shown on the original path. Reflection gives the same
bit to each pair of corresponding vertices. The two middle
vertices have bit \(x_4\), and the endpoints have bit zero.}
\label{fig:path-bits}
\end{figure}

\begin{proof}
Let \(d=4t\) and \(n=2d+2\). Denote reflection of the original
path by \(\rho\). Since \(T_{2,4}\) commutes with \(\rho\) and
\(\rho\) fixes the initial graph, it fixes every iterate. Each
selected set is thus a union of reflected pairs. So is each
cumulative set, by \eqref{eq:composition}. Reflection has no
fixed vertex on this even path, so both sides of the cumulative
cut are even. Lemma~\ref{lem:degree} now gives the original degree
parity at every vertex at every step. The two endpoints remain
odd and are never selected. Hence both endpoint membership bits
are zero throughout the orbit.

The \(d\) interior vertices in the first half of the path
determine the cumulative switching set. Let their membership
bits be \(x_1,\ldots,x_d\), in order starting next to the endpoint.
Figure~\ref{fig:path-bits} shows the bits for \(d=4\).
Let \(\mathbb F_2\) denote the field with two elements, with
arithmetic modulo \(2\).
Put \(x_0=0\), \(x_{d+1}=x_d\), and let \(s=\sum_{i=1}^d x_i\)
in \(\mathbb F_2\). The cumulative set has size twice the number
of ones in the first half. Since \(n\equiv2\pmod4\), the size of
the side opposite vertex \(i\), divided by two and reduced modulo
two, is \(s+x_i\). The parity of its path neighbors across the
cut is \(x_{i-1}+x_{i+1}\). By Lemma~\ref{lem:degree}, the vertex
is selected when
\[
 s+x_i+x_{i-1}+x_{i+1}=0 \quad\text{in }\mathbb F_2.
\]
Adding this selection indicator to \(x_i\), we obtain the update
\begin{equation}\label{eq:path}
 x_i'=1+s+x_{i-1}+x_{i+1}.
\end{equation}

Write \eqref{eq:path} as \(x'=Ax+\mathbf1\), where \(A=B+J\),
\((Bx)_i=x_{i-1}+x_{i+1}\), and \(Jx=s\mathbf1\).
The boundary conditions used in \(B\) are \(x_0=0\) and
\(x_{d+1}=x_d\). If \(Bx=0\), the even entries are zero and
the odd entries are equal. Since \(d\) is even, the right
boundary condition forces the odd entries to be zero as well.
Thus \(B\) is invertible. Also \(B^{-1}\mathbf1\) is the vector
formed by repeating \((0,1,1,0)\). Its coordinate sum is zero.
If \(Ax=0\), then \(x=sB^{-1}\mathbf1\). Taking the coordinate
sum gives \(s=0\) and then \(x=0\). Therefore \(A\) is invertible,
and the affine update is a permutation of \(\mathbb F_2^d\).
The orbit starting with \(x=0\) is periodic.

Let \(e_i\) be the \(i\)-th coordinate vector and put \(e_0=0\).
Since \(d\) is even, \(A\mathbf1=e_1\). For \(1\le i<d\),
\[
 Ae_i=e_{i-1}+e_{i+1}+\mathbf1.
\]
It follows by induction that the span of
\(\mathbf1,A\mathbf1,A^2\mathbf1,\ldots\) contains all the
coordinate vectors. These vectors are the successive differences
of states along the orbit, since the first difference is
\(\mathbf1\) and each further difference is obtained by applying
\(A\). If the period is \(p\), the \(p\) differences along a cycle
sum to zero, so their span has dimension at most \(p-1\).
Consequently \(d\le p-1\).

With the endpoints fixed at zero, each state vector gives a
unique labeled graph. Indeed, two switching sets give the same
graph only when their symmetric difference is empty or full,
and their difference omits the endpoints. By Lemma~\ref{lem:pathiso},
an isomorphism between two states is either the identity or
\(\rho\). Each of these fixes both states on the given labels,
so the isomorphism implies equality. This proves agreement of the
two periods.
\end{proof}

\subsection{An exact period criterion}

Let \(A\) be the matrix in the proof of Theorem~\ref{thm:paths},
and let \(f_t(X)=\det(XI-A)\) over \(\mathbb F_2\). The criterion
below relates the orbit period to the order of a polynomial over
\(\mathbb F_2\). For the corresponding relation for linear
recurring sequences, see \cite[Chap.~8]{LidlNiederreiter}.

\begin{proposition}\label{prop:exactpath}
The exact period of \(P_{8t+2}\) under \(T_{2,4}\) is the least
positive integer \(p\) such that
\[
 (X+1)f_t(X)\mid X^p-1
 \qquad\text{in }\mathbb F_2[X].
\]
\end{proposition}
\begin{proof}
Starting with the zero vector, the state at step \(p\) is
\[
 (I+A+\cdots+A^{p-1})\mathbf1.
\]
The proof of Theorem~\ref{thm:paths} shows that the vectors
\(A^j\mathbf1\), \(j\ge0\), span \(\mathbb F_2^{4t}\).
If \(g(A)\mathbf1=0\) for a polynomial \(g\), then \(g(A)\)
also annihilates every \(A^j\mathbf1\), so \(g(A)=0\).
Thus the monic polynomial of least degree annihilating
\(\mathbf1\) is the minimal polynomial of \(A\), and its degree
is \(4t\) because \(\mathbf1\) is cyclic. It is therefore \(f_t\).
Consequently the state returns to zero at step \(p\) if and only
if \(f_t(X)\) divides \(1+X+\cdots+X^{p-1}\). Multiplying by
\(X+1=X-1\) gives the stated criterion. The two meanings of
period agree by Theorem~\ref{thm:paths}.
\end{proof}

For \(t=1\), we obtain \(f_1(X)=X^4+X^3+1\). The polynomial
\(X^{15}-1\) is divisible by \((X+1)f_1(X)\), whereas
\(X^3-1\) and \(X^5-1\) are not. Hence \(P_{10}\) has period
\(15\). The following values were computed by the same criterion.
\[
\begin{array}{c|rrrr}
t&1&2&3&4\\ \hline
\text{Order of path}&10&18&26&34\\
\text{Exact period}&15&254&455&16\,383
\end{array}
\]

\section{Computed examples}\label{sec:computation}

A small number of computations illustrate the preceding results
and the effect of adding one branch to a fan. Let \(Q(k,j)\) be
the graph obtained by adjoining a new leaf to vertex \(j\) of
the path \(1,\ldots,k\), then adjoining a hub adjacent to every
vertex of the resulting tree.

\begin{center}
\begin{tabular}{@{}lrrrrrl@{}}
\toprule
Graph & \(m\) & \(r\) & \(\mu\) & \(p\) & \(\delta(G_\mu)\) &
  \((q,\delta(G_{\mu+q}))\) \\
\midrule
\(F_{11}\) & 3 & 2 & 1 & 10 & 2 & \((2,4), (5,3)\) \\
\(F_{15}\) & 4 & 3 & 0 & 35 & 2 & \((5,5), (7,5)\) \\
\(P_{22}\) & 4 & 2 & 1 & 511 & 2 & \((7,10), (73,8)\) \\
\(Q(6,3)\) & 5 & 3 & 1 & 6 & 2 & \((2,1), (3,3)\) \\
\(Q(21,5)\) & 3 & 0 & 5 & 131 & 4 & \((1,9)\) \\
\(Q(22,10)\) & 4 & 3 & 0 & 508 & 2 & \((4,5), (254,7)\) \\
\bottomrule
\end{tabular}
\end{center}

At each step we computed the vertex degrees, selected the vertices
with degree congruent to \(r\) modulo \(m\), and toggled every pair
across the cut. In each row the first repeated labeled edge set
occurs at step \(\mu+p\) and equals the edge set at step \(\mu\).
Proposition~\ref{prop:transient} gives the same transient length
\(\mu\) up to isomorphism.

Write \(\delta(G)\) for the minimum degree of \(G\). The last
column lists \((q,\delta(G_{\mu+q}))\) for each maximal proper
divisor \(q\) of \(p\). Each of these minimum degrees differs
from \(\delta(G_\mu)\), so \(G_{\mu+q}\not\simeq G_\mu\).
The period up to isomorphism divides \(p\) by
Proposition~\ref{prop:transient}. If it were a proper divisor of
\(p\), it would divide one of the listed values of \(q\), forcing
an isomorphism at that step. Thus the period up to isomorphism
is \(p\) in every row.

\section{Further questions}

Proposition~\ref{prop:exactpath} determines the period of
\(P_{8t+2}\) by a polynomial divisibility test. It would be of
interest to express the period directly in terms of \(t\). The
examples on fans also suggest finding which periods occur under
each fixed modular rule as the path order varies. Finally, the
part-size description in Section~\ref{sec:multipartite} gives a finite problem for
complete multipartite graphs. One may ask how the possible periods
depend on the number of parts.


\newpage
\begin{thebibliography}{9}
\bibitem{VanLintSeidel}
J. H. van Lint and J. J. Seidel, Equilateral point sets in elliptic
geometry, \emph{Proc. Koninklijke Nederlandse Akademie van
Wetenschappen, Series A} 69(3) (1966), 335--348.

\bibitem{Seidel}
J. J. Seidel, A survey of two-graphs, in
\emph{Atti Convegno Internazionale Teorie Combinatorie}
(Rome, 1973), Tomo I, Accademia Nazionale dei Lincei, 1976,
pp.~481--511.

\bibitem{Identity}
S. V. Gervacio, \emph{On identity Seidel switches},
\href{https://arxiv.org/abs/2601.04530v4}{arXiv:2601.04530v4}, 2026.

\bibitem{Parameterized}
E. Jel\'{i}nkov\'{a}, O. Such\'{y}, P. Hlin\v{e}n\'{y}, and
J. Kratochv\'{i}l, Parameterized problems related to Seidel's
switching, \emph{Discrete Mathematics \& Theoretical Computer
Science} 13(2) (2011), 19--42, \href{https://doi.org/10.46298/dmtcs.542}
{doi:10.46298/dmtcs.542}.

\bibitem{GD}
S. V. Gervacio and D. S. Detablan,
\emph{Dynamic Seidel Switch Functions and Induced Graph Operators},
presentation at ALGECOM 2026, De La Salle University, Manila,
Philippines, 10--11 April 2026 (presented on 11 April).

\bibitem{Fundamental}
S. V. Gervacio, A fundamental theorem on graph operators,
\emph{Mathematics Open} 4 (2025), 2550010,
\href{https://doi.org/10.1142/S2811007225500105}
{doi:10.1142/S2811007225500105}. Preprint: \href{https://arxiv.org/abs/2412.11083}{arXiv:2412.11083}.

\bibitem{MallowsSloane}
C. L. Mallows and N. J. A. Sloane, Two-graphs, switching classes
and Euler graphs are equal in number, \emph{SIAM Journal on Applied
Mathematics} 28(4) (1975), 876--880,
\href{https://doi.org/10.1137/0128070}{doi:10.1137/0128070}.

\bibitem{LidlNiederreiter}
R. Lidl and H. Niederreiter, \emph{Finite Fields}, 2nd ed.,
Cambridge University Press, Cambridge, 1996,
\href{https://doi.org/10.1017/CBO9780511525926}
{doi:10.1017/CBO9780511525926}.
\end{thebibliography}
\end{document}